\documentclass[11pt,a4paper]{amsart}

\usepackage[T1]{fontenc}
\usepackage[utf8]{inputenc}
\usepackage{lmodern}
\usepackage{amsmath,amssymb,amsthm,mathtools}
\usepackage[margin=26mm,top=24mm,bottom=25mm]{geometry}
\usepackage{microtype}
\usepackage[hidelinks]{hyperref}
\usepackage{xcolor}
\usepackage{tikz}
\tikzstyle{every picture}=[line width=.7pt,minimum size=3pt,every label/.append style={font=\normalsize},label distance=2pt]
\tikzstyle{every node}=[font=\normalsize,circle,draw=black,fill=black,inner sep=0pt,minimum width=1.3pt]
\usepackage[labelformat=simple]{subcaption}

\makeatletter
\newtheorem*{rep@theorem}{\rep@title}
\newcommand{\newreptheorem}[2]{%
\newenvironment{rep#1}[1]{%
 \def\rep@title{#2 \ref{##1}}%
 \begin{rep@theorem}}%
 {\end{rep@theorem}}}
\makeatother

\theoremstyle{plain} 
\newtheorem{thm}{Theorem}[section]
\newtheorem{lem}[thm]{Lemma}
\newtheorem{conjecture}{Conjecture}
\newtheorem{prop}[thm]{Proposition}
\newtheorem{cor}[thm]{Corollary}
\newreptheorem{theorem}{Theorem}

\theoremstyle{definition} 
\newtheorem{example}[thm]{Example}

\newcommand{\CC}{\mathcal C}

\DeclareMathOperator{\depth}{depth}
\DeclareMathOperator{\pd}{pd}

\DeclareMathOperator{\gin}{gin}

\title{A combinatorial characterization of Cohen-Macaulay binomial edge ideals}
\author{Davide Bolognini, Antonio Macchia, Francesco Strazzanti}
\date{}

\address{{\small Davide Bolognini, Dipartimento di Ingegneria Industriale e Scienze Matematiche, Universit\`a Politecnica delle Marche, Via Brecce Bianche, 60131 Ancona, Italy}}
\email{{\small d.bolognini@univpm.it}}
\address{{\small Antonio Macchia, independent researcher}}
\email{{\small macchia.antonello@gmail.com}}
\address{{\small Francesco Strazzanti, Dipartimento di Scienze Matematiche e Informatiche, Scienze Fisiche e Scienze della Terra, Universit\`a di Messina, Viale Ferdinando Stagno d’Alcontres 31, 98166 Messina, Italy.}}
\email{{\small francesco.strazzanti@unime.it}}



\begin{document}

\begin{abstract}
We provide a combinatorial characterization of Cohen-Macaulayness for binomial edge ideals proving that this is equivalent to the accessibility of the underlying graph, settling an open conjecture. In particular, Cohen-Macaulayness is independent of the characteristic of the field.
\end{abstract}

\maketitle

\section*{Introduction}
Binomial edge ideals are binomial ideals generated by the $2$-minors of a $2 \times n$ generic matrix whose column indices correspond to the edges of a graph. More precisely, given a field $K$ and a finite simple graph $G$ with vertex set $[n]$ and edge set $E(G)$, the \emph{binomial edge ideal} of $G$ is
\[
J_G = (x_i y_j - x_j y_i : \{i,j\} \in E(G)) \subseteq R = K[x_i, y_i : i \in [n]].
\]
Since their introduction in \cite{HHHKR} and \cite{O11}, they have given rise to a prolific line of research covering several algebraic invariants and properties, such as regularity \cite{RMSMK}, depth \cite{RMSMK22}, graded Betti numbers \cite{P23}, Koszulness \cite{LMMP}, Gorensteinness \cite{GM}, Cohen-Macaulayness. For a general account on these topics see for instance \cite{HHO} and \cite{SM}. Some of them can be studied through combinatorial lenses: for example, one of the first results, \cite[Theorem 3.2]{HHHKR}, ties together the minimal prime ideals of $J_G$ to \emph{cut sets}, special disconnecting subsets of vertices of the graph $G$. As a consequence, the height of $J_G$ and its unmixedness can be described in combinatorial terms, see \cite[Section 3]{HHHKR}. Also Cohen-Macaulayness has been studied from a combinatorial perspective in several papers, for example \cite{EHH11}, \cite{RR}, \cite{R19}.

More than ten years ago, we started chasing a combinatorial characterization of Cohen-Macaulay binomial edge ideals, hoping to push forward the combinatorial interpretation of algebraic properties of these ideals. In our first paper \cite{BMS1}, we classified the bipartite graphs whose binomial edge ideal is Cohen-Macaulay by explicitly describing the structure of these graphs. For bipartite graphs, we further proved the equivalence between the Cohen-Macaulayness of $R/J_G$ and a purely combinatorial condition on $G$ that we later called \emph{accessibility} (see \cite{BMS2}): $G$ is \emph{accessible} if $J_G$ is unmixed and the cut sets of $G$ form an \emph{accessible set system}, i.e., every nonempty cut set $S$ contains a vertex $s$ such that $S \setminus \{s\}$ is again a cut set. Accessible set systems were introduced by Korte and Lovász \cite{KL} in the study of matroids and their generalizations. 

In the following paper \cite{BMS2} we started a systematic study of Cohen-Macaulay binomial edge ideals and accessible graphs, formulating the following

\begin{conjecture}\label{mainConj}
Let $G$ be a graph. Then, $R/J_G$ is Cohen-Macaulay if and only if $G$ is accessible.
\end{conjecture}

In the same paper, we proved the first implication, $R/J_G$ Cohen-Macaulay $\Rightarrow$ $G$ accessible \cite[Theorem 3.5]{BMS2}, using a result by Àlvarez Montaner \cite[Corollary 3.11]{A19}, which relates Cohen-Macaulayness to the vanishing of the reduced cohomology groups of a certain poset arising from the minimal prime ideals of $J_G$. 

To study the reverse implication, we introduced the notion of \emph{strongly unmixed} binomial edge ideals. This property depends only on the graph, and we proved that it implies Cohen-Macaulayness. Therefore,
\begin{gather*}\label{CMimplications}
J_G \text{ strongly unmixed } \Rightarrow R/J_G \text{ Cohen-Macaulay } \Rightarrow G \text{ accessible}. \tag{$\ast$}
\end{gather*}

We were able to prove that accessibility implies strong unmixedness, hence Conjecture \ref{mainConj}, for two important classes of graphs: chordal and traceable graphs, see \cite[Theorems 6.4 and 6.8]{BMS2}. The latter result recovers the characterization for bipartite graphs \cite[Corollary 6.9]{BMS2}.

We then used a more computational approach, trying to convince ourselves that Conjecture \ref{mainConj} was true or secretly hoping to find an elusive counterexample. In \cite{BMRS1}, together with Rinaldo, we extended previous computational results by verifying Conjecture \ref{mainConj} theoretically for all graphs with up to 12 vertices \cite[Theorem 3.22]{BMRS1} and developing an algorithm that allowed us to computationally check the conjecture for all graphs with up to $15$ vertices and all blocks with up to $11$ vertices with the addition of whiskers \cite[Theorem 4.6]{BMRS1}. Indeed, in \cite{SS24}, Saha and Sengupta show that for the equivalence of the conditions in \eqref{CMimplications}, it is enough to consider blocks with whiskers.

In \cite[Theorem 2]{LMRR}, Lerda, Mascia, Rinaldo and Romeo generalized \cite[Theorem 3.5]{BMS2} by proving that if $R/J_G$ satisfies Serre's condition $(S_2)$, then $G$ is accessible. In an article co-authored with Rinaldo, we proved the reverse implication \cite[Theorem 4.8]{BMRS2}, establishing a weaker version of Conjecture \ref{mainConj}. The proof, inspired by the techniques used in \cite{LMRR} and by the results in \cite{CDG} and \cite{CV}, uses the combinatorial structure of the Stanley–Reisner simplicial complex $\Delta_G$ of $\gin(J_G)$, a multigraded generic initial ideal of $J_G$ studied by Conca, De Negri and Gorla in \cite{CDG}. Another key step in our proof consists in proving the equivalence between accessibility and {\em strong accessibility} for the collection $\CC(G)$ of cut sets of $G$ with $J_G$ unmixed, \cite[Theorem 3.9]{BMRS2}. Accessible graphs motivated further research on binomial edge ideals, see for instance \cite{HS}, \cite{LMRR}, \cite{RM}, \cite{RS23}, \cite{SS25}.

We finally arrive at the last chapter of this saga, where we use everything we learnt about accessible graphs and their cut sets to settle Conjecture \ref{mainConj}. The proof relies on the following new results that we present here:
\begin{itemize}
  \item The projective dimension of $R/J_G$ is $\max_{v \in [n]}\pd(R/J_{G_v})$ (Theorem \ref{PDmax}), where $G_v$ is the graph obtained from $G$ by completing the neighborhood of $v$. We prove this result using the description of the facets of the Stanley-Reisner complex $\Delta_G$ of $\gin(J_G)$.
  \item As a consequence, in Proposition \ref{CMsuffCondition} we obtain a sufficient condition for the Cohen-Macaulayness of $R/J_G$ in terms of the Cohen-Macaulayness of $R/J_{G_v}$ and $R/J_{G_v - v}$.
  \item In Proposition \ref{accessibleComponent}, we prove that accessibility of a graph $G$ is inherited by the connected components of $G-S$ where $S$ is a cut set of $G$, provided that unmixedness passes to the components. This is a extension of \cite[Propositions 5.2 and 5.14]{BMS2} to any cut set (instead of a cut vertex) and uses the equivalence of accessibility and strong accessibility for the family of cut sets of a graph $G$ with $J_G$ unmixed \cite[Theorem 3.9]{BMRS2}.
\end{itemize}

These results lead to the proof of the missing implication, $G$ accessible implies $R/J_G$ Cohen-Macaulay, finally obtaining:

\begin{reptheorem}{mainTheorem}
For every graph $G$, the following are equivalent:
\begin{enumerate}
   \item $R/J_G$ is Cohen-Macaulay;
    \item $R/J_G$ satisfies Serre's condition $(S_2)$;
    \item $J_G$ is unmixed and $\CC(G)$ is strongly accessible;
    \item $G$ is accessible.
\end{enumerate}
In particular, Cohen-Macaulayness of $R/J_G$ is independent  of the field $K$.
\end{reptheorem}

\section{On projective dimension and depth}\label{depthsection}

Let $K$ be a field and $n \in \mathbb{N}$, $n \geq 1$. Given a finite simple graph $G$ on the vertex set $V(G) = [n]$ and edge set $E(G)$, the {\em binomial edge ideal} associated to the graph $G$ is
\[
 J_G = (x_i y_j - x_j y_i : \{i,j\}\in E(G)) \subseteq R = K[x_i,y_i : i \in [n]].
\]

Given a subset $S \subseteq V(G)$, denote by $G-S$ the induced graph on the vertices $V(G) \setminus S$. If $S=\{v\}$, we write $G-v$ instead of $G-\{v\}$. Let $c_G(S)$ denote the number of connected components of $G-S$. In this setting, the number $c_G(\varnothing)$ is the number $c$ of connected components of $G$. A subset $S \subseteq V(G)$ is a {\em cut set} of $G$ if $S=\varnothing$ or $c_G(S)>c_G(S\setminus\{s\})$, for every $s\in S$. A {\em cut vertex} is a cut set of cardinality $1$.

Given a cut set $S$ of $G$, we say that a vertex $v \in S$ {\em reconnects} some connected components $G_1,\ldots,G_r$ of $G-S$, meaning that if we add back $v$ to $G-S$, together with all edges of $G$ incident to $v$ and in the vertices of $G-S$, then $G_1,\ldots,G_r$ are in the same connected component. 

Let $\CC(G)$ be the family of cut sets of $G$. The elements of
$\CC(G)$ correspond to minimal primes of the ideal $J_G$, see \cite{HHHKR}. The minimal prime decomposition of $J_G$ shows that
$J_G$ is {\em unmixed} (i.e. its minimal primes have the same height) if and only if $c_G(S)=|S|+c$ for every
$S\in\CC(G)$, see \cite[Lemma 3.1]{HHHKR}. In this case $\dim (R/J_G)=n+c$, and in particular $\dim (R/J_G)=n+1$ when $G$ is connected.

The module $R/J_G$ is {\em Cohen-Macaulay} (over $K$) if $\depth(R/J_G)=\mathrm{dim}(R/J_G)$. Since by the Auslander-Buchsbaum formula $\pd(R/J_G) + \depth(R/J_G) = 2n$, if $G$ is connected and $J_G$ is unmixed, then $R/J_G$ is Cohen-Macaulay if and only if $\pd(R/J_G)=n-1$. This is equivalent to $\pd(R/J_G) \leq n-1$, because in this case $\depth(R/J_G) \geq n+1$.

Given a vertex $v \in V(G)$, we denote by $G_v$ the graph obtained from $G$ by adding all the missing edges between the vertices in the neighborhood $N_G(v)$ of $v$ in $G$. By \cite[Lemma 4.5]{BMS2} we have that
\[
\CC(G_v) = \{S \in \CC(G) : v \notin S\}.
\]

Using some known results, we study the projective dimension  in two specific cases. 

\begin{lem}\label{lemmaPD}
Let $G$ be a graph on the vertex set $V$. Let $v \in V$, $f \notin V$ a new vertex and $T \subseteq V$. Consider the induced graph $G[T]$ and the graph $G \cup \{v,f\}$ on $V \cup \{f\}$ obtained from $G$ by adding the edge $\{v,f\}$. Then
\begin{enumerate}
    \item $\pd(R/J_{G[T]}) \leq \pd(R/J_G)$;
    \item $\pd(R[x_f,y_f]/J_{G \cup \{v,f\}})= \max \{\pd(R/J_G),\ \pd(R/J_{G_v})+1\}.$
\end{enumerate}
\end{lem}
\begin{proof}
By \cite[Corollary 2.2]{MM} we have that $\beta_{i,j}(R/J_{G[T]}) \leq \beta_{i,j}(R/J_G)$ for every $i,j \in \mathbb{N}$. Recalling that $\pd(R/J_G) = \max \{i \in \mathbb{N}: \beta_{i,j}(R/J_G) \neq 0 \text{  for some   } j \in \mathbb{N}\},$ this implies $(1)$. 

The claim in $(2)$ follows from \cite[Theorem 4.2]{JSV}, since $J_{G \cup \{v,f\}} = J_G + (x_vy_f-x_fy_v)$ is a Betti splitting, i.e., $\beta_{i,j}(J_{G \cup \{v,f\}}) = \beta_{i,j}(J_G) + \beta_{i-1,j-2}(J_{G_v})$, for every $i \geq 1$, $j \geq 2$.
\end{proof}

In the next result we obtain the projective dimension of $R/J_G$ as the maximum of $\pd(R/J_{G_v})$ over $v \in [n]$. In the proof we use a multigraded generic initial ideal introduced in \cite{CDG}. We recall some notation and facts from \cite[Section 2]{BMRS2}. Given a graph $G$, the ideal $J_G$ is homogeneous with respect to the $\mathbb{Z}^n$-grading on $R$ given by $\mathrm{deg}(x_i)=\mathrm{deg}(y_i)=e_i \in \mathbb{Z}^n$, for $i=1,\ldots,n$ (where $(e_i)_j = 1$ if $j=i$ and $0$ otherwise). In \cite[Theorem 3.1]{CDG}, Conca, De Negri and Gorla described a $\mathbb{Z}^n$-graded generic initial ideal of $J_G$, denoted by $\mathrm{gin}(J_G) \subseteq R$, proving that $\mathrm{gin}(J_G)$ is a radical monomial ideal. Thus, $\mathrm{gin}(J_G)=I_{\Delta_G}$ is the Stanley-Reisner ideal of a simplicial complex $\Delta_G$ on the vertices $x_1,\ldots,x_n,y_1,\ldots,y_n$. Since $\mathrm{gin}(J_G)$ is a square-free monomial ideal, \cite[Corollary 2.7]{CV} ensures that
\[
\depth(R/J_G) = \depth(R/\mathrm{gin}(J_G)) = \depth(K[\Delta_G]).
\]

In \cite[Lemma 2.1]{BMRS2} we provide the following description of the facets of $\Delta_G$; notice that the same description holds even if $G$ is not connected. Given $S \in \mathcal{C}(G)$, a subset $W \subseteq V(G-S)$ is a {\em transversal} of $G-S$ if $|W \cap G_i|=1$ for every $i = 1,\ldots,c_G(S)$, where $G_i$ are the connected components of $G-S$. We denote by $\mathcal{T}(S)$ the set of all transversals of $G-S$. For each $S \in \CC(G)$ and $W \in \mathcal{T}(S)$, we define the monomial
\[
F(S,W) = \prod_{i \notin S} y_i \prod_{j \in W}x_j \in R.
\]
By identifying the set $\{y_i: i \notin S\} \cup \{x_j: j \in W\}$ with the monomial $F(S,W)$, we have that the facets of $\Delta_G$ are given by $$\{F(S,W): S \in \mathcal{C}(G), W \in \mathcal{T}(S)\}.$$ 

Given a simplicial complex $\Delta$, recall that the {\em link} of a face $F \in \Delta$ is the simplicial complex $\mathrm{link}_{\Delta}(F)=\{E \in \Delta: F \cap E=\varnothing, F \cup E \in \Delta\}.$ The complex $\Delta \neq \{\varnothing\}$ is {\em acyclic over $K$} if $\widetilde{H}_i(\Delta,K)=0$ for every $i \geq 0$, where $\widetilde{H}_i(\Delta,K)$ denotes the {\em reduced $i$-th simplicial homology} group with coefficients in $K$. If all facets of $\Delta$ contain the same vertex $v$, we say that $\Delta$ is a {\em cone with apex $v$}, which is acyclic over every field. Recall that, by \cite[Section 3.6.1]{Jonsson}, we have
\begin{gather*}\label{depthformula}
\depth(K[\Delta]) = \min\{i+1+|F|: F \in \Delta, i \geq -1, \widetilde{H}_i(\mathrm{link}_{\Delta}(F),K) \neq 0\}. \tag{$\star$}
\end{gather*}

Notice that this formulation for $\depth(K[\Delta])$ follows essentially from Hochster's formula.

\begin{thm}\label{PDmax}
For every graph $G$, we have
\[
\pd(R/J_G) = \max_{v\in V(G)} \pd(R/J_{G_v}) \quad \text{ and } \quad
\depth(R/J_G) = \min_{v\in V(G)} \depth(R/J_{G_v}).
\]
\end{thm}

\begin{proof}
Let $v \in V(G)$. We claim that the facets of $\Delta_{G_v}$ are the facets of $\Delta_G$ containing $y_v$. In fact, $F$ is a facet of $\Delta_{G}$ containing $y_v$ if and only if $F = F(S,W)$ with $S \in \CC(G)$, $v \notin S$ and $W$ a transversal of $G-S$. Since $v \notin S$, this is equivalent to saying that $S \in \CC(G_v)$ and $W$ is a transversal of $G_v-S$.

We claim that the minimum in \eqref{depthformula} for $\Delta_{G_v}$ is attained by a non-empty face $F \in \Delta_{G_v}$ containing $y_v$: in fact, if $y_v \notin F$, then $\mathrm{link}_{\Delta_{G_v}}(F)$ is a cone with apex $y_v$, hence it is acyclic. Therefore $\mathrm{link}_{\Delta_G}(F) = \mathrm{link}_{\Delta_{G_v}}(F)$, and then $\depth(R/J_G) = \depth(K[\Delta_G]) \leq \depth(K[\Delta_{G_v}]) = \depth(R/J_{G_v})$. Thus
\[
\depth(R/J_G) \leq \min_{v\in V(G)} \depth(R/J_{G_v}).
\]

Choose $F \in \Delta_G$ and $i \geq -1$ such that $\depth(K[\Delta_G]) = i+1+|F|$, with $\widetilde{H}_i(\mathrm{link}_{\Delta_G}(F),K) \neq 0$. We claim that there exists $v$ such that $y_v \in F$.

\begin{itemize}
\item If $F = \varnothing$, we show that $\mathrm{link}_{\Delta_G}(\varnothing)=\Delta_G$ is acyclic over every field. Notice that every facet of $\Delta_G$ containing $x_1$ contains $y_1$. Then $x_1$ is dominated by $y_1$ in the sense of \cite[Remark 2.2]{BM12}. By \cite[Remark 2.4]{BM12} we may remove all the faces containing $x_1$, obtaining a simplicial complex with the same homology as $\Delta_G$. By iterating the dominance argument on the remaining faces containing $x_2,\dots,x_n$, we are left with the simplex $y_1 \cdots y_n$ which has the same homology as $\Delta_G$ and is acyclic over every field.
\item Assume that $F \neq \varnothing$ does not contain any of $y_1, \dots, y_n$ and let $x_j \in F$. In this case, for any facet $F'$ containing $F$, we have $y_j \in F'$, hence $\mathrm{link}_{\Delta_G}(F)$ is a cone with apex $y_j$, which is acyclic over every field.
\end{itemize}

We conclude that there exists $v \in V(G)$ such that $y_v \in F$. Then $F$ is a facet of $\Delta_{G_v}$ with $\mathrm{link}_{\Delta_G}(F) = \mathrm{link}_{\Delta_{G_v}}(F)$ and in this case $\depth(R/J_G) = \depth(R/J_{G_v})$, as desired. The equality for the projective dimension follows from the Auslander-Buchsbaum formula.
\end{proof}

Recall that a {\em clique} of $G$ is a complete induced subgraph of $G$. If $N_G(v)$ is a clique, we say that the vertex $v$ is \emph{free}. A {\em leaf} is a free vertex such that $|N_G(v)| = 1$. In the following result we show a sufficient condition ensuring the Cohen-Macaulayness of $R/J_G$.

\begin{prop}\label{CMsuffCondition}
Let $G$ be a graph obtained from a connected graph $B$ by attaching a leaf $f_z$ at each vertex $z$ of a set $Z\subseteq V(B)$. Assume that
\begin{enumerate}
\item $J_G$ is unmixed,
\item $R/J_{G_v}$ is Cohen-Macaulay, for every $v\in V(B)$,
\item $R/J_{G_z-z}$ is Cohen-Macaulay, for every $z\in Z$.
\end{enumerate}
Then $R/J_G$ is Cohen-Macaulay.
\end{prop}
\begin{proof}
For $U \subseteq Z$, let $B^U$ be the graph obtained from $B$ by attaching a leaf $f_z$ at each vertex $z \in U$. In other words, $B^U$ is the subgraph of $G$ induced on the vertices $V(B) \cup \{f_z: z \in U\}$. Notice that $B^\varnothing = B$ and $B^Z = G$. We prove that $\pd(R/J_{B^U}) \leq n-1$ by induction on $|U| \geq 0$. 

If $|U|=0$, for each $v\in V(B)$, the graph $B_v$ is the subgraph of $G_v$
induced on $V(B)$. By Lemma \ref{lemmaPD} $(1)$ and assumption $(2)$ we obtain
\[
\pd(R/J_{B_v})\le \pd(R/J_{G_v})=n-1,
\]
and Theorem \ref{PDmax} therefore yields
\[
\pd(R/J_B)=\max_{v \in V(B)} \pd(R/J_{B_v})\le n-1.
\]

Assume now $|U| \geq 1$. Let $z \in U$ and consider the graph $H = B^{U \setminus \{z\}}$. By induction, $\pd(R/J_H) \leq n-1$. The graph $H_z$ is an induced subgraph of the graph $G_z-f_z$. Note that $G_z-f_z$ and $G_z-z$ are isomorphic, because $z$ and $f_z$ are free vertices in the same clique. By assumption $(3)$, $R/J_{G_z-z}$ and $R/J_{G_z-f_z}$ are Cohen-Macaulay, hence $\pd(R/J_{G_z-f_z})=n-2$. Thus by Lemma \ref{lemmaPD} $(1)$ we obtain $\pd(R/J_{H_z}) \leq \pd(R/J_{G_z-f_z})=n-2$ and by Lemma \ref{lemmaPD} $(2)$ we get
\[
\pd(R/J_{B^U})=\mathrm{max} \{\pd(R/J_H),\pd(R/J_{H_z})+1\} \leq n-1.
\]
In particular, $B^Z = G$ and $\pd(R/J_G) \leq n-1$. Since $J_G$ is unmixed by assumption $(1)$, this is enough to conclude that $R/J_G$ is Cohen-Macaulay.
\end{proof}

\section{The proof of the conjecture}
In this section we prove that $G$ accessible implies that $R/J_G$ is Cohen-Macaulay. From \cite[Definition 2.2]{BMS2}, a graph $G$ is \emph{accessible} if $J_G$ is unmixed and for every nonempty $S\in\CC(G)$ there exists $s \in S$ such that $S\setminus\{s\}\in\CC(G)$, i.e., $\CC(G)$ is an accessible set system in the sense of \cite[p. 360]{KL}. Moreover, $\CC(G)$ is \emph{strongly accessible} if for every $S \subsetneq T$ cut sets of $G$, there exists $t \in T \setminus S$ such that $T \setminus \{t\} \in \CC(G)$. Recall that for an accessible graph $G$, the set of its cut sets is strongly accessible, see \cite[Remark 3.2 and Theorem 3.9]{BMRS2}. This is a key notion in the proof of the next result, an extension of \cite[Propositions 5.2 and 5.14]{BMS2} that characterizes when accessibility is inherited by the connected components obtained by the removal of a cut set.

\begin{prop}\label{accessibleComponent}
Let $G$ be a connected and accessible graph, $S \in \CC(G)$ and $D$ a connected component of $G-S$. The following conditions are equivalent:
\begin{enumerate}
\item $D$ is accessible;
\item $J_D$ is unmixed;
\item $S \cup T \in \CC(G)$ for all $T \in \CC(D)$;
\item $\CC(D) = \{T \subseteq V(D) : S \cup T \in \CC(G)\}$.
\end{enumerate}
\end{prop}

\begin{proof}
Given $T\in\CC(D)$, we have $c_G(S\cup T)=c_G(S)-1+c_D(T)=|S|+c_D(T)$. Since $G$ is connected and $J_G$ is unmixed, by \cite[Lemma 3.1]{BMRS1} it follows that $S\cup T$ is a cut set of $G$ exactly when $c_G(S\cup T)=|S|+|T|+1$, which is equivalent to $c_D(T)=|T|+1$. This immediately yields the equivalence between $(2)$ and $(3)$. 

As for $(4)$, note that $\{T \subseteq V(D) : S \cup T \in \CC(G)\} \subseteq \CC(D)$ is always true, while the converse is exactly $(3)$. Hence, the last three conditions are equivalent.

Moreover, $(1)$ implies $(2)$ by definition of accessible graph. Thus, it is enough to assume that $(2)$ and $(4)$ hold and prove that $\CC(D)$ is an accessible set system. Given $T \in \CC(D)$ with $T \neq \varnothing$, condition $(4)$ guarantees that $S \cup T \in \CC(G)$. Since $\mathcal{C}(G)$ is strongly accessible by \cite[Theorem 3.9]{BMRS2}, from $S\subsetneq S\cup T$ it follows that there exists $t\in T$ with $S\cup(T\setminus\{t\})\in\CC(G)$. Therefore, $T\setminus\{t\}\in\CC(D)$ by $(4)$.
\end{proof}

\begin{example}
Let $G$ be the graph in Figure \ref{G92StronglyUnmixed}, whose cut sets are
\begin{align*}
\CC(G) = & \{\varnothing, \{2\}, \{7\}, \{8\}, \{2,7\}, \{2,8\}, \{4,8\}, \{7,8\}, \{2,4,8\}, \\ 
& \ \ \{2,5,7\}, \{2,5,8\}, \{2,7,8\}, \{3,4,8\}, \{2,5,7,8\} \}.
\end{align*}
\vspace{-5mm}
\begin{figure}[ht!]
\centering
\begin{subfigure}[t]{0.32\textwidth}
\centering
\begin{tikzpicture}[scale=0.9]
  \useasboundingbox (-0.9,-0.55) rectangle (4.4,2.05);
  \node[label={below:{\small $1$}}] (a) at (-0.5,0) {};
  \node[label={below:{\small $2$}}] (b) at (1,0) {};
  \node[label={below:{\small $3$}}] (c) at (2.5,0) {};
  \node[label={above:{\small $4$}}] (d) at (0,0.75) {};
  \node[label={above:{\small $5$}}] (e) at (1.25,0.75) {};
  \node[label={above:{\small $6$}}] (f) at (-0.5,1.5) {};
  \node[label={above:{\small $7$}}] (g) at (1,1.5) {};
  \node[label={above:{\small $8$}}] (h) at (2.5,1.5) {};
  \node[label={above:{\small $9$}}] (i) at (4,1.5) {};
  \draw (-0.5,0) -- (1,0) -- (2.5,0) -- (1.25,0.75) -- (0,0.75) -- (1,0) -- (2.5,1.5) -- (1,1.5) -- (0,0.75)
    (-0.5,1.5) -- (1,1.5)
    (2.5,0) -- (2.5,1.5) -- (4,1.5)
    (1.25,0.75) -- (2.5,1.5);
\end{tikzpicture}
\caption{An accessible graph $G$} \label{G92StronglyUnmixed}
\end{subfigure}\hfill
\begin{subfigure}[t]{0.32\textwidth}
\centering
\begin{tikzpicture}[scale=0.9]
  \useasboundingbox (-0.9,-0.55) rectangle (4.4,2.05);
  \node[label={below:{\small $1$}}] (a) at (-0.5,0) {};
  \node[label={below:{\small $3$}}] (c) at (2.5,0) {};
  \node[label={above:{\small $4$}}] (d) at (0,0.75) {};
  \node[label={above:{\small $5$}}] (e) at (1.25,0.75) {};
  \node[label={above:{\small $6$}}] (f) at (-0.5,1.5) {};
  \node[label={above:{\small $7$}}] (g) at (1,1.5) {};
  \node[label={above:{\small $9$}}] (h) at (4,1.5) {};
  \draw (2.5,0) -- (1.25,0.75) -- (0,0.75)
    (1,1.5) -- (0,0.75)
    (-0.5,1.5) -- (1,1.5);
\end{tikzpicture}
\caption{The graph $H_1 = G - \{2,8\}$ is accessible} \label{H1accessible}
\end{subfigure}\hfill
\begin{subfigure}[t]{0.32\textwidth}
\centering
\begin{tikzpicture}[scale=0.9]
  \useasboundingbox (-0.9,-0.55) rectangle (4.4,2.05);
  \node[label={below:{\small $1$}}] (a) at (-0.5,0) {};
  \node[label={below:{\small $2$}}] (b) at (1,0) {};
  \node[label={below:{\small $3$}}] (c) at (2.5,0) {};
  \node[label={above:{\small $4$}}] (d) at (0,0.75) {};
  \node[label={above:{\small $5$}}] (e) at (1.25,0.75) {};
  \node[label={above:{\small $6$}}] (f) at (-0.5,1.5) {};
  \node[label={above:{\small $9$}}] (h) at (4,1.5) {};
  \draw (-0.5,0) -- (1,0) -- (2.5,0) -- (1.25,0.75) -- (0,0.75) -- (1,0);
\end{tikzpicture}
\caption{The graph $H_2 = G - \{7,8\}$ with $J_{G \setminus \{7,8\}}$ not unmixed} 
\label{H2notAccessible}
\end{subfigure}
\caption{}\label{PropAccessibleComponent}
\end{figure}
\vspace{-3mm}

One can check that $G$ is accessible. We want to show that, depending on the cut set $S$ that we choose, the components of $G-S$ may be or not be accessible. Consider the cut sets $S_1 = \{2,8\}$ and $S_2 = \{7,8\}$. The graph $H_1 = G - S_1$ in Figure \ref{H1accessible} is accessible: it has $3$ connected components, the isolated vertices $1$ and $9$ and the path $3,5,4,7,6$, whose binomial edge ideal is Cohen-Macaulay (\cite[Corollary 1.2]{EHH11}), hence accessible. The graph $H_2 = G - S_2$ in Figure \ref{H2notAccessible} is not accessible: its connected components are the isolated vertices $6$ and $9$ and the subgraph $D$ on the vertices $[5]$ with edges $E(D) = \{ \{1,2\}, \{2,3\}, \{2,4\}, \{3,5\}, \{4,5\} \}$. Choosing $T = \{3,4\} \in \CC(D)$, the set $S_2 \cup T = \{3,4,7,8\}$ is not a cut set of $G$, hence $J_D$ is not accessible by Proposition \ref{accessibleComponent}.
\end{example}

We are now ready to prove the missing implication of \cite[Conjecture 1.1]{BMS2}.

\begin{thm}\label{mainTheorem}
For every graph $G$, the following are equivalent:
\begin{enumerate}
   \item $R/J_G$ is Cohen-Macaulay;
    \item $R/J_G$ satisfies Serre's condition $(S_2)$;
    \item $J_G$ is unmixed and $\CC(G)$ is strongly accessible;
    \item $G$ is accessible.
\end{enumerate}
In particular, Cohen-Macaulayness of $R/J_G$ is independent  of the field $K$.
\end{thm}

\begin{proof}
The implication $(1) \Rightarrow (2)$ always holds, while the equivalence $(2) \Leftrightarrow (4)$ is proved in \cite[Theorem 4.8]{BMRS2} and $(3) \Leftrightarrow (4)$ is established in \cite[Theorem 3.9]{BMRS2}. Therefore, we only need to prove the implication $(4) \Rightarrow (1)$.

Assume by contradiction that there exists an accessible graph $G$ such that $R/J_G$ is not Cohen-Macaulay. Choose such a graph $G$ with the minimum number of vertices $n$ and, among all such graphs with $n$ vertices, with the maximum number of edges.

By \cite[Remark 2.4]{BMS2}, $G$ is accessible (respectively $R/J_G$ is Cohen-Macaulay) if and only if its connected components are. Hence, $G$ is connected by minimality with respect to the number of vertices. Moreover, $n \ge 4$: if $n \leq 3$, then $G$ is either a single edge, or a path with two edges or a triangle, and in all cases $R/J_G$ is Cohen-Macaulay. We distinguish between two cases.

\textbf{Case 1:} {\it Every free vertex of $G$ is a leaf}. Let $B$ be the induced subgraph of $G$ obtained by deleting all leaves, and let $Z$ be the set of neighbors of the leaves of $G$. Two leaves cannot be attached to the same vertex $z$ because $z$ is a cut vertex and removing it would leave at least three components since $n \ge 4$, contradicting the unmixedness of $J_G$. 

We want to apply Proposition \ref{CMsuffCondition} to the graph $G$. Since $G$ is accessible, by \cite[Lemma 4.5]{BMS2} the graph $G_v$ is accessible. Since no vertex of $B$ is free in $G$, we deduce that $R/J_{G_v}$ is Cohen-Macaulay for every $v \in V(B)$ by the minimality of $G$, because $G_v$ is accessible with $n$ vertices and more edges than $G$.

For $z \in Z$, let $f_z$ be its leaf. Since in the graph $G_z$ both $z$ and $f_z$ are free and belong to the same clique, it follows that $\CC(G_z-z)=\CC(G_z)$ and $c_{G_z-z}(S)=c_{G_z}(S)$ for every $S \in \CC(G_z)$. Hence $G_z-z$ is an accessible graph, because $G_z$ is. By the minimality of the number of vertices of $G$, it follows that $R/J_{G_z-z}$ is Cohen-Macaulay. By Proposition \ref{CMsuffCondition}, it follows that $R/J_G$ is Cohen-Macaulay, a contradiction.

\textbf{Case 2:} {\it There exists a free vertex $w$ of $G$ that is not a leaf.}
By \cite[Lemma 4.1 and Proposition 4.11]{BMS2}, there exists a cut vertex $v$ of $G$ such that $w \in N_G(v)$. By the unmixedness of $J_G$, we have that $G-v$ has exactly two connected components $G_1, G_2$ and we assume $w \in V(G_1)$. From $|V(G_1)| \ge 2$, it follows that $w$ is not a leaf.

Let $T \in \CC(G_1)$. Since a free vertex does not belong to any cut set by \cite[Proposition 2.1]{RR}, $w \notin T$. We claim that $T \cup \{v\} \in \CC(G)$. In fact, adding back $v$ to $G-(T \cup \{v\})$ we reconnect $w$ to $G_2$; on the other hand, restoring a vertex of $T$ reconnects some connected components of $G_1 - T$ because $T \in \CC(G_1)$. By Proposition \ref{accessibleComponent}, it follows that $G_1$ is accessible and by minimality of the number of vertices of $G$ we conclude that $R/J_{G_1}$ is Cohen-Macaulay. Consider the set $P = N_G(v) \cap V(G_1)$.

\textbf{Subcase 2.1:} \textit{The set $P$ is not a clique.} We claim that $R/J_{G_2}$ is Cohen-Macaulay.   Consider two non-adjacent vertices $a,b \in P$. Let $S \subseteq V(G) \setminus \{a,b\}$ be a set, minimal with respect to inclusion, such that in $G-S$ the vertices $a$ and $b$ lie in different connected components. It follows that $v \in S$, because it is adjacent to both $a$ and $b$; moreover, $S \subseteq V(G_1) \cup \{v\}$. Notice that $S \in \CC(G)$, and $G_2$ is a component of $G-S$. Moreover, given $T \in \CC(G_2)$, we have that $S \cup T \in \CC(G)$: indeed, any $s\in S$ reconnects $a$ and $b$ by minimality of $S$; on the other hand, any $t\in T$ reconnects components inside $G_2$ because $T \in \CC(G_2)$ and $v \in S$. By Proposition~\ref{accessibleComponent}, the graph $G_2$ is accessible and from the minimality of the number of vertices of $G$, it follows that $R/J_{G_2}$ is Cohen-Macaulay, as desired. 

Consider the following short exact sequence (see \cite[Section 4.7]{O11})
\[
0 \rightarrow R/J_G \rightarrow R/J_{G_v} \oplus R/(J_{G-v}+(x_v,y_v)) \rightarrow R/(J_{G_v-v}+(x_v,y_v)) \rightarrow 0.
\]

Since $v$ is a cut vertex, it is not free, so $G_v$ has more edges than $G$. As $G_v$ is accessible, maximality of the number of edges of $G$ implies that $R/J_{G_v}$ is Cohen-Macaulay. Moreover, $R/(J_{G-v}+(x_v,y_v)) = R/(J_{G_1} + J_{G_2}+(x_v,y_v))$ is Cohen-Macaulay, because $R/J_{G_1}$ and $R/J_{G_2}$ are Cohen-Macaulay. By \cite[Corollary 5.16]{BMS2}, the graph $G_v-v$ is accessible and then, again by the minimality of $G$, we have that $R/(J_{G_v-v}+(x_v,y_v))$ is Cohen-Macaulay. Hence,
\[
  \depth(R/J_{G_v})=n+1,\ \ \depth(R/(J_{G-v}+(x_v,y_v)))=n+1,\ \ \depth(R/(J_{G_v-v}+(x_v,y_v)))=n,
\]
and the Depth Lemma \cite[Lemma 3.1.4]{V94} ensures that $\depth(R/J_G)=n+1$. Therefore $R/J_G$ is Cohen-Macaulay, a contradiction. 

\textbf{Subcase 2.2:} \textit{The set $P$ is a clique.}
In this case $P = \{w\} \cup N_{G_1}(w)$. Consider the graph $H = G[V(G_2)\cup\{v,w\}]$, the graph obtained from $G$ by replacing the connected component $G_1$ with the edge $\{v, w\}$. Since $w$ is a leaf in $H$ and $P$ is a clique, we have
\[
\CC(H) = \{S \in \CC(G) : S \subseteq V(G_2) \cup \{v\}\}.
\]
It follows that $H$ is accessible. In fact, $J_H$ is unmixed because for every $S \in \CC(H)$, we have $c_H(S) = c_G(S) = |S|+1$ and $\CC(H)$ is accessible because $\CC(G)$ is. As $|V(G_1)| \ge 2$, by minimality of the number of vertices of $G$, $R/J_H$ is Cohen-Macaulay.

Let $\widetilde{G}$ be the graph obtained by gluing the graphs $G_1$ and $H$ along the vertex $w$, which is free in both. By \cite[Theorem 2.7]{RR} we have that $R/J_{\widetilde{G}}$ is Cohen-Macaulay. Now $N_{\widetilde{G}}(w) = N_{G_1}(w)\cup\{v\}$, hence $\widetilde{G}_w = G$ and by Theorem~\ref{PDmax} we get
\[
\pd(R/J_G) \le \pd(R/J_{\widetilde{G}}) = n-1.
\]
We conclude that $R/J_G$ is Cohen-Macaulay, a contradiction.
\end{proof}

In \cite[Hypothesis 1]{SS24}, Saha and Sengupta introduce an assumption in order to prove their main results on Cohen-Macaulayness: if $R/J_G$ is Cohen-Macaulay and $J_{G - v}$ is unmixed for a cut vertex $v$ of $G$, then $R/J_{G - v}$ is Cohen-Macaulay. As a consequence of Theorem \ref{mainTheorem}, we confirm the validity of this assumption and prove a more general version for arbitrary cut sets. In particular, now \cite[Corollary 3.18]{SS24} holds without Hypothesis 1, answering in the affirmative \cite[Problem 7.2]{BMS2}.

\begin{cor}
Suppose $R/J_G$ is Cohen-Macaulay and $S \in \CC(G)$. Let $D$ be a connected component of $G-S$. Then the following are equivalent:
\begin{enumerate}
\item $R/J_D$ is Cohen-Macaulay;
\item $J_D$ is unmixed.
\end{enumerate}
In particular, if $J_{G-S}$ is unmixed, then $R/J_{G-S}$ is Cohen-Macaulay.
\end{cor}

\begin{proof}
We may assume $G$ connected by \cite[Remark 2.4]{BMS2}. Let $D$ be a connected component of $G-S$ and suppose that $J_D$ is unmixed. Since $R/J_G$ is Cohen-Macaulay, by Theorem \ref{mainTheorem}, we have that $G$ is accessible and by Proposition \ref{accessibleComponent}, the subgraph $D$ is also accessible. Again by Theorem \ref{mainTheorem} we conclude that $R/J_D$ is Cohen-Macaulay.

The final claim follows from \cite[Remark 2.4]{BMS2} since unmixedness, accessibility and Cohen-Macaulayness pass to connected components.
\end{proof}

\noindent\textbf{Acknowledgements}
The first and third authors are members of the ``National Group for Algebraic and Geometric Structures, and their Applications'' (GNSAGA - INdAM). 
\vspace{2mm}

\noindent\textbf{AI declaration.} The authors acknowledge the use of OpenAI ChatGPT during the preparation of this manuscript and take full responsibility for the content of the paper.


\begin{thebibliography}{00}
\setlength{\itemsep}{2pt}\setlength{\parsep}{0pt}\setlength{\parskip}{0pt}

\bibitem{A19} {\sc J.~Àlvarez~Montaner}, \textit{Local cohomology of binomial edge ideals and their generic initial ideals}, Collect. Math. \textbf{71} (2020), 331--348.

\bibitem{BM12} {\sc J.A.~Barmak, E.G.~Minian}, \textit{Strong Homotopy Types, Nerves and Collapses}, Discrete \& Computational Geometry, \textbf{47} (2012), 301--328.

\bibitem{BMRS1} {\sc D.~Bolognini, A.~Macchia, G.~Rinaldo, F.~Strazzanti}, \textit{Cohen-Macaulay binomial edge ideals of small graphs}, J. Algebra, \textbf{638} (2024), 189--213.

\bibitem{BMRS2} {\sc D.~Bolognini, A.~Macchia, G.~Rinaldo, F.~Strazzanti},
\textit{A combinatorial characterization of $S_2$ binomial edge ideals},
European J. Combin. \textbf{126} (2025), 104123.

\bibitem{BMS1} {\sc D.~Bolognini, A.~Macchia, F.~Strazzanti}, \textit{Binomial edge ideals of bipartite graphs}, European J. Combin. \textbf{70} (2018), 1--25.

\bibitem{BMS2} {\sc D.~Bolognini, A.~Macchia, F.~Strazzanti}, \textit{Cohen-Macaulay binomial edge ideals and accessible graphs}, J. Algebraic Combin. \textbf{55} (2022), 1139--1170.

\bibitem{CDG} {\sc A.~Conca, E.~De~Negri, E.~Gorla}, \textit{Cartwright–Sturmfels ideals associated to graphs and linear spaces}, J. Comb. Algebra \textbf{2} (2018), 231--257.

\bibitem{CV} {\sc A.~Conca, M.~Varbaro}, \textit{Square-free Gr\"obner degenerations}, Invent. Math. \textbf{221} (2020), 713--730.

\bibitem{EHH11} {\sc V.~Ene, J.~Herzog, T.~Hibi}, \textit{Cohen-Macaulay binomial edge ideals}, Nagoya Math. J. \textbf{204} (2011), 57--68.

\bibitem{GM} {\sc R.~González‐Martínez}, \textit{Gorenstein binomial edge ideals}, Math. Nachrichten \textbf{294}(10) (2021), 1889--1898.

\bibitem{HS} {\sc B.~Hajra, R.~Sarkar}, \textit{On Binomial Edge Ideals of Corona of Graphs},  Mediterr. J. Math. \textbf{22}(7) (2025), article 181.

\bibitem{HHHKR} {\sc J.~Herzog, T.~Hibi, F.~Hreinsdóttir, T.~Kahle, J.~Rauh}, \textit{Binomial edge ideals and conditional independence statements}, Adv. Appl. Math. \textbf{45} (2010), 317--333.

\bibitem{HHO} {\sc J.~Herzog, T.~Hibi, H.~Ohsugi}, \textit{Binomial ideals}, Graduate Texts in Mathematics \textbf{279} (2018), Springer, Cham.

\bibitem{JSV} {\sc A.~V.~Jayanthan, A.~Sivakumar, A.~Van Tuyl},
\textit{Partial Betti splittings with applications to binomial edge ideals}, Collect. Math. (2026).

\bibitem{Jonsson} {\sc J.~Jonsson}, \textit{Simplicial Complexes of Graphs}, Lecture Notes in Mathematics \textbf{1928}, Springer (2008).

\bibitem{KL} {\sc B.~Korte, L.~Lovász}, \textit{Structural properties of greedoids}, Combinatorica \textbf{3} (1983), 359--374.

\bibitem{LMMP} {\sc A.~LaClair, M.~Mastroeni, J.~McCullough, I.~Peeva}, \textit{Koszul binomial edge ideals}, Forum Math. Sigma \textbf{14} (2026)

\bibitem{LMRR} {\sc A.~Lerda, C.~Mascia, G.~Rinaldo, F.~Romeo}, \textit{$(S_2)$-condition and Cohen-Macaulay binomial edge ideals}, J. Algebraic Combin. \textbf{57} (2023), 589--615.

\bibitem{MM} {\sc K.~Matsuda, S.~Murai}, \textit{Regularity bounds for binomial edge ideals}, J. Commut. Algebra \textbf{5} (2013), 141--149.

\bibitem{O11} {\sc M.~Ohtani}, \textit{Graphs and ideals generated by some $2$-minors}, Comm. Algebra \textbf{39}(3) (2011), 905--917.

\bibitem{P23} {\sc I.~Peeva}, \textit{Closed binomial edge ideals},  J. Reine Angew. Math. \textbf{2023}(803) (2023), 1--33.

\bibitem{RM} {\sc P.~Ramírez-Moreno}, \textit{On the symbolic F-splitness of binomial edge ideals}, J. Pure Appl. Algebra \textbf{229}(5) (2025), 107922.

\bibitem{RR} {\sc A.~Rauf, G.~Rinaldo}, \textit{Construction of Cohen–Macaulay binomial edge ideals}, Comm. Algebra \textbf{42}(1) (2014), 238--252.

\bibitem{R19} {\sc G.~Rinaldo}, \textit{Cohen-Macaulay binomial edge ideals of cactus graphs}, J. Algebra Appl. \textbf{18}(4) (2019), article 1950072, 18 pp.

\bibitem{RS23} {\sc G.~Rinaldo, R.~Sarkar}, \textit{Level and pseudo-Gorenstein binomial edge ideals}, J. Algebra \textbf{632} (2023), 363--383.

\bibitem{RMSMK} {\sc M.~Rouzbahani~Malayeri, S.~Saeedi~Madani, D.~Kiani}, \textit{A proof for a conjecture on the regularity of binomial edge ideals}, J. Comb. Theory, Series A, \textbf{180} (2021), article 105432.

\bibitem{RMSMK22} {\sc M.~Rouzbahani~Malayeri, S.~Saeedi~Madani, D.~Kiani}, \textit{On the depth of binomial edge ideals of graphs}, J. Algebr. Comb. \textbf{55} (2022), 827--846.

\bibitem{SM} {\sc S.~Saeedi~Madani}, \textit{Binomial Edge Ideals: A Survey}, in: Ene, V., Miller, E. (eds) \emph{Multigraded Algebra and Applications. NSA 2016}, Springer Proceedings in Mathematics \& Statistics, vol \textbf{238} (2018), pp. 83--94, Springer, Cham.

\bibitem{SS24} {\sc K.~Saha, I.~Sengupta}, \textit{Cohen-Macaulay property of binomial edge ideals with girth of graphs}, J. Algebra \textbf{658} (2024), 533--555.

\bibitem{SS25} {\sc K.~Saha, I.~Sengupta}, \textit{Cohen–Macaulay binomial edge ideals in terms of blocks with whiskers}, J. Algebra Appl. \textbf{24}(12) (2025), 2550294.

\bibitem{V94} {\sc W.~V.~Vasconcelos}, \textit{Arithmetic of Blowup Algebras}, London Mathematical Society, Lecture Note Series \textbf{195}, Cambridge University Press, Cambridge, 1994.

\end{thebibliography}
\end{document}